\documentclass[10pt]{article}
\usepackage[a4paper,hmargin=18mm,vmargin=18mm]{geometry}
\usepackage{amsmath,amssymb,mathpazo,microtype,tikz}
\usepackage[hidelinks]{hyperref}
\hypersetup{pdfauthor={Itai Benjamini},pdftitle={Recurrence of local limits in hyperbolic three-space}}
\newcommand{\HH}{\mathbb H}
\newcommand{\E}{\mathbb E}
\newcommand{\topic}[1]{\par\smallskip\noindent\textcolor{sea}{\textbf{#1}}\enspace}
\newcommand{\en}{\mathcal E}
\AtBeginDocument{\setlength{\abovedisplayskip}{6pt}\setlength{\belowdisplayskip}{6pt}}
\definecolor{sea}{RGB}{0,101,106}
\definecolor{rust}{RGB}{164,64,22}
\begin{document}

\begin{center}
{\LARGE Recurrence of local limits in hyperbolic three-space\par}
\medskip Itai Benjamini
\end{center}
\begin{abstract}
Every local (BS) limit $(G,o)$ of finite connected subgraphs of the dyadic box graph in hyperbolic three-space is almost surely recurrent. For every such limit, the expected range of simple random walk on $G$ from $o$ up to time $n$ is at most $C n/\log\log n$ for large $n$, averaging over the rooted graph and the walk. On the dyadic horoball, the BS limit of growing graph balls, the expected range is of order $n/\log\log n$.
\end{abstract}

Tile upper half-space by the boxes $Q\times[2^j,2^{j+1})$, where $Q$ runs over the dyadic squares of side $2^j$ in the plane, $j\in\mathbb Z$. Join each box to its four horizontal neighbours and to its parent above. Each box has four children, so the graph contains a transient tree.

Take a sequence of finite connected pieces, each rooted at a uniform vertex. We have a Benjamini--Schramm (BS) limit $(G,o)$ if rooted balls of every fixed radius converge in law to those about $o$. The pieces need neither be induced nor exhaust the graph.

\textbf{Theorem 1.} \emph{Every such limit is almost surely recurrent.}

For the bounded-degree planar analogue see the author and Schramm~\cite{bs}.

\topic{Grids in parallel.}
Keep levels zero and above and stand on the bottom grid. On a square grid a dyadic annulus contributes resistance of order one. Doubling the mesh leaves about a quarter as many edges and doubles the typical drop per edge for a radial voltage. The energy stays of the same order.

Between horizontal radii $2^k$ and $2^{k+1}$ we have roughly $k$ such grids in parallel. This suggests resistance of order $1/k$ across the annulus, just enough for recurrence on summing over $k$. But in an arbitrary piece there may be many finer grids \emph{below} us. Here the choice of root matters.

\topic{Below a typical box.}
In a finite piece $F$, take the side of the uniform root $o$ as unit and its horizontal centre as origin. Let $N_j(R)$ count boxes of side $2^j$ with centre projecting within distance $R$ of zero. For $R\ge1$,
\[
N_j(R)\lesssim (R/2^j)^2\quad(1\le 2^j\le R),\qquad
\E N_j(R)\lesssim R^2\quad(j<0).
\]
For $j<0$ a full grid would give order $4^{-j}R^2$ boxes. To see why the factor $4^{-j}$ drops out on averaging, let each root send one unit of mass to each box it counts at this level. How many roots can count a given box~$x$?

{\centering\begin{tikzpicture}[x=1cm,y=.82cm,font=\small,>=stealth]
\foreach \a/\t in {0/{Fix the root $o$},7.6/{Fix the lower box $x$}}{
\begin{scope}[shift={(\a,0)}]
\node at (0,1.84) {\t};
\foreach \k in {-2,...,2}{
\draw[sea!70,fill=sea!7] (\k-.5,1.14) rectangle (\k+.5,1.49);
\fill[sea] (\k,1.315) circle (.033);}
\foreach \k in {-20,...,19}{
\draw[sea!65,thin,fill=sea!7] (\k/8,0) rectangle (\k/8+.125,.13);
\fill[sea] (\k/8+.0625,.065) circle (.015);}
\end{scope}}
\foreach \k in {-16,-12,-8,-4,0,4,12,16}
\draw[->,black!45,thin] (0,1.315)--(\k/8+.0625,.15);
\foreach \k in {-1,1,2}
\draw[->,black!45,thin] (7.6+\k,1.315)--(7.6+1.0625,.15);
\foreach \a in {0,7.6}{
\draw[rust,thick,->] (\a,1.315)--(\a+1.0625,.14);
\fill[rust] (\a,1.315) circle (.05) node[above right,inner sep=1pt] {$o$};
\fill[rust] (\a+1.0625,.065) circle (.045) node[below=2pt] {$x$};}
\end{tikzpicture}\par}

All senders have the same side $H$, namely $2^{-j}$ times the side of $x$. They lie on a grid of mesh $H$ within horizontal distance $RH$ of $x$. Thus each box receives at most $O(R^2)$ units. At a uniform root the expected mass sent equals the expected mass received. For a related mass transport see Lee~\cite[Lemma 2.8, preprint]{lee}.

\topic{A voltage of small energy.}
For recurrence we seek a finitely supported voltage, one at the root, of arbitrarily small energy. To let it fall off sideways and upwards, put $s=\max(1,|z|,2^j)$ for a box with horizontal centre $z$. Start with $f=1$ at $s=1$, drop linearly by $a_k$ on $[2^k,2^{k+1}]$, $0\le k<K$, and stay zero thereafter. Take decreasing drops summing to one.

Charge each edge to an endpoint minimizing $s$. If $2^k\le s<2^{k+1}$ there, then $j\le k$ and $s$ changes by $O(2^j)$ across the edge. Since the slopes decrease in magnitude, the voltage changes by $O(a_k2^{j-k})$ for $k<K$.

For $0\le j\le k$, square this and multiply by the $O(4^{k-j})$ boxes to get energy $O(a_k^2)$ per grid. For $j<0$ there are only $O(4^k)$ boxes on average, giving $O(4^j a_k^2)$. \emph{All the finer grids together cost at most $O(a_k^2)$ in expectation, the bound for a single grid above us.}

As for resistors in series, take drops proportional to the suggested resistances. With $H_K=\sum_{i=1}^K1/i$,
\[
a_k=\frac1{(k+1)H_K},\qquad
\E\en(f)=\E\sum_{vw\in E(F)}(f(v)-f(w))^2
\lesssim\sum_{k<K}(k+1)a_k^2=\frac1{H_K}.
\]
\topic{Passing to the limit.}
Tiny boxes can carry the voltage arbitrarily far down. Cut it off in graph distance by taking
$g(v)=\min\{f(v),(1-d_F(o,v)/M)_+\}$. Its support meets at most $M$ lower levels, so has expected size $O(M4^K)$ by our counts. On edges meeting the support the voltage change is at most the larger of $1/M$ and the change in $f$. Thus $\E\en(g)\lesssim 1/H_K+4^K/M$.

We need no coordinates in the limit. The minimum energy with voltage one at $o$ and zero outside the $M$-ball is a bounded function of the rooted $(M+1)$-ball. Its expectation obeys the same bound in the BS limit. Let $M\to\infty$ and then $K\to\infty$. The conductance to infinity has expectation zero, proving recurrence.\hfill$\square$

\newpage
\setlength{\parskip}{4pt plus 1pt minus 1pt}
{\large\bfseries How much ground can the walk cover?}\par

Write $R_n$ for the number of distinct vertices visited through time $n$. The grids suggest a resistance of order $H_K$ out to horizontal distance $2^K$. We need only a rough relation between distance and time. Taking $2^K$ to be any small fixed power of $n$ already gives $H_K$ of order $\log\log n$.

\textbf{Theorem 2.} \emph{For every BS limit $(G,o)$ in Theorem 1, simple random walk on $G$ from $o$ satisfies
$\E R_n\lesssim n/\log\log n$, averaging over both $(G,o)$ and the walk. On the dyadic horoball, $\E R_n\asymp n/\log\log n$.}

The range can be much smaller. Long geodesic segments give the line as their BS limit, with $\E R_n\asymp\sqrt n$.

\topic{Last visits.}
Write $q_n(x)$ for the probability that a walk from $x$ avoids $x$ at times $1,\ldots,n$, and put $q_0=1$. Counting each vertex at its last visit and applying the Markov property on the given graph gives
\begin{equation}\label{last}
\E R_n=\sum_{i=0}^n\E q_{n-i}(X_i).
\end{equation}
Set aside the trivial singleton case. Under degree bias the rooted graph is stationary~\cite{bc}, by reversibility on the finite pieces. The sum then becomes $\sum_{m=0}^n\E q_m(o)$. Since the two laws have bounded density ratios, it suffices to show $\E q_n(o)\lesssim1/\log\log n$ under the original law.

\topic{Returning by time $n$.}
For recurrence we only needed a voltage of small energy. To make a return likely by time $n$, we also want its support small compared with $n$. For any $0\le g\le1$ of finite support with $g(x)=1$,
\begin{equation}\label{test}
q_n(x)\lesssim \en(g)+|\operatorname{supp}g|/n .
\end{equation}
For this estimate and the matching lower bound we use the hitting probability $u_m(v)=\Pr_v(T_x\le m)$, with $T_x$ the first visit to $x$, counting time zero.

For the walk kernel $P$, $Pu_m=u_{m+1}$ off $x$ and $1-Pu_m(x)=q_{m+1}(x)$. Write $d$ for degree, $A_m=d(x)q_{m+1}(x)$ and $\en(g,h)$ for the sum of products of edge differences. Summation by parts gives
\[
A_m=\en(g,u_m)+\sum_v d(v)g(v)(u_{m+1}-u_m)(v).
\]
Taking $g=u_m$ gives $\en(u_m)\le A_m$. Thus for general $g$ the first term is at most $(\en(g)+A_m)/2$. Average over $0\le m<n$. At each vertex the increments telescope to $u_n-u_0\le1$, so the last term costs at most $9|\operatorname{supp}g|/n$ on average. Since $A_m\ge d(x)q_n(x)$, this proves~\eqref{test}.

Use the voltage $g$ from the recurrence proof on the finite pieces. We get
\[
\E q_n(o)\lesssim\frac1{H_K}+\frac{4^K}{M}+\frac{M4^K}{n}.
\]
Take $M=\lfloor\sqrt n\rfloor$ to balance the last two terms and $K=\lfloor(\log_2 n)/8\rfloor$. This gives the desired bound, which passes to the limit since $q_n$ depends only on the rooted $n$-ball.

The recurrence and upper range bounds extend to bounded-degree graphs quasi-isometric to $\HH^3$. Assign each vertex to the box containing its image. The fibres have bounded diameter, hence bounded size, so both counting estimates survive up to constants. Along an edge the level changes by $O(1)$ and $s$ by $O(2^j)$. Now $M$ steps reach $O(M)$ lower levels, which suffices.

\topic{The limit of graph balls.}
First take a box and all its descendants down to depth $m$, with the induced edges. As $m\to\infty$ the BS limit is a stack of full grids, the \emph{dyadic horoball}. Counting boxes gives the law of the height $J$ of the root above the bottom, $\Pr(J=j)=\tfrac34\,4^{-j}$, $j\ge0$. Given $J$, the successive positions among siblings, starting at the root and going up, are independent and uniform. These choices specify how the grids sit over one another.

For bounded root height, a fixed graph radius sees only bounded horizontal distances in bottom units, so the sides and top disappear in probability.

Graph balls have the same limit. Below the level of its centre $c$, a ball consists of whole families of descendants. Indeed, a shortest path can always be chosen to go up, across and then down. Project the path to its highest level by taking ancestors. Vertical edges collapse and horizontal edges project to edges or points. The path already paid for the climb and descent.

In particular, if $v$ is a descendant $h$ levels below a box $w$ at the level of $c$, such a shortest path from $c$ to $v$ passes through $w$. Hence $\operatorname{dist}(c,v)=\operatorname{dist}(c,w)+h$. Below each such $w$ the ball of radius $m$ contains exactly the descendants down to depth $m-\operatorname{dist}(c,w)$.

Most of the volume lies in deep families. To finish at or above the level of $c$ a path of this form can descend at most $m/2$ steps. There are $m+1$ choices of climb, $O(m^2)$ horizontal destinations and $O(4^{m/2})$ possible descendants. This gives $o(4^m)$ boxes, whereas $c$ alone has $4^m$ descendants at depth $m$. Families of bounded depth are therefore negligible too. Given its family the root is uniform, so in a deep family the edges to other families disappear from view as before. This proves BS convergence even for varying centres.

\newpage
{\large\bfseries The matching lower bound on the horoball}\par

We counted the grids as if they were in parallel. Changing grids costs something, but we can still attain the order $n/\log\log n$. This holds even from a fixed box, with constants depending on its height.

\topic{Two random rays.}
By~\eqref{last} the lower bound follows if $q_n(x)\gtrsim1/\log\log n$ uniformly in $x$. Recall that the hitting probability $u=u_{n-1}$ has energy at most $d(x)q_n(x)$. To bound this energy from below, send a unit current from $x$ to places where $u$ is small. By Cauchy--Schwarz it suffices to do this at a cost of $O(\log\log n)$ in energy.

Average over random paths. The cost is bounded by the expected number of edges shared by two independent paths, counted with multiplicity. A random direction in the plane already gives bounded expected overlap per dyadic annulus. To gain the factor $1/k$, also randomize \emph{how fast to climb}. Now the paths must agree on a level to share an edge in the same stage.

Take the centre of $x$ as origin, its side as unit and its level as zero. Follow the planar ray $(s,bs)$ with $b$ uniform in $[0,1]$. Independently choose $a$ uniformly in $[0,1/2]$. Up to $s=1$ follow the boxes crossed at level zero. Thereafter use
\[
\text{level }j_k=\lfloor ak\rfloor\qquad(2^k\le s\le 2^{k+1},\quad 0\le k<L).
\]
Take a parent step between stages whenever the level increases. Choosing a fresh level each time could cost order $k$ steps. One choice of $a$ gives order $k$ possible levels and at most one climb per doubling. Almost surely the ray misses grid corners and changes levels inside a square.

Stop at $s=2^L$ with $L=\lceil4\log_2 n\rceil$. We limited the climbing rate to keep the terminal box $Y$ small compared with the spread of the endpoints. This makes $\E u(Y)$ small. By a union bound and reversibility,
\[\sum_v d(v)u(v)\le\sum_{i<n}\sum_v d(v)P^i(v,x)=nd(x).\]
Given the final level, the endpoint is uniform on a segment of length $2^L$, while each box has side at most $2^{L/2}$. Thus each box has probability at most $2^{-L/2}\le n^{-2}$, giving $\E u(Y)=O(1/n)$.

\topic{Counting shared edges.}
Count a parent step in the stage just completed, at the finer level. In stage $k$ the two levels agree with probability $O(1/(k+1))$. Given agreement at level $j$, the slopes are still independent and uniform. Within the stage the first path uses $O(2^{k-j})$ edges, each at most once. The second uses any specified one with probability $O(2^{j-k})$, by the length of the interval of slopes meeting an incident box (the finer box for a parent edge). Thus the conditional expected overlap is bounded.

Write $w_{k,e}$ for the probability of using edge $e$ in stage $k$ and $w_e$ for its expected total traversal count. Then $\sum_e w_{k,e}^2$ is precisely the expected overlap in stage $k$. Each edge can occur in only boundedly many stages, since its horizontal distance from the start is comparable to $2^k$ for large $k$. Including the bounded initial segment, Cauchy--Schwarz gives
\[
\sum_e w_e^2\lesssim 1+\sum_{k<L}\sum_e w_{k,e}^2
\lesssim 1+\sum_{k<L}\frac1{k+1}\lesssim\log L .
\]

Summing edge differences $\nabla_e u$ along our paths and using $\en(u)\le d(x)q_n(x)$ gives
\[
1-\E u(Y)\le\sum_e w_e|\nabla_e u|
\le\Big(\sum_e w_e^2\Big)^{1/2}\en(u)^{1/2}
\lesssim\sqrt{(\log L)\,q_n(x)}.
\]
Thus $q_n(x)\gtrsim1/\log\log n$ uniformly in $x$. Counting last visits gives the lower bound.

\topic{Starting at a fixed box.}
Return to heights measured from the bottom. For the upper bound in any full-plane realization, use the same $K$ and centre $f$ at a box $x$ of height $h\le K$, measuring scales relative to $x$. Each of the $h$ finer grids costs $O(a_k^2)$ per annulus by ordinary counting. Thus $\en(f)\lesssim(1+h)/H_K$ and the support has size $O(4^{K+h})=O(\sqrt n)$. By~\eqref{test}, $q_n(x)\lesssim(1+h)/\log\log n$, trivially also for $h>K$.

It remains to see that the walk spends little time high up. The level chain is reversible with weights $\pi_j=d_j4^{-j}$, where $d_0=5$ and $d_j=9$ above. From level $r$, the probability of level $j$ at any time is at most $\pi_j/\pi_r$. Thus the mean level stays bounded and~\eqref{last} gives the upper bound.\hfill$\square$

{\small\noindent\emph{Acknowledgment.} ChatGPT was central in developing and checking the arguments and in writing the paper. Needless to say, the chat takes full responsibility for the text.\par}
\begingroup\small
\renewcommand{\refname}{\normalsize References}
\makeatletter\renewcommand{\section}{\@startsection{section}{1}{0pt}{5pt}{1pt}{\normalfont\normalsize\bfseries}}\makeatother

\endgroup

\begin{thebibliography}{3}\setlength{\itemsep}{0pt}\setlength{\parskip}{0pt}
\bibitem{bc} I. Benjamini and N. Curien, \href{https://arxiv.org/abs/1011.2526}{Ergodic theory on stationary random graphs}, \emph{Electron. J. Probab.} 17 (2012), paper 93.
\bibitem{bs} I. Benjamini and O. Schramm, Recurrence of distributional limits of finite planar graphs, \emph{Electron. J. Probab.} 6 (2001), paper 23.
\bibitem{lee} J. R. Lee, \href{https://arxiv.org/abs/1701.01598}{Conformal growth rates and spectral geometry on distributional limits of graphs}, \emph{Ann. Probab.} 49 (2021), 2671--2731.
\end{thebibliography}
\end{document}